\documentclass{ifacconf}

\usepackage{babel}
\usepackage{graphicx}
\usepackage{amsmath,amsfonts}
\usepackage{mathtools}
\usepackage{natbib}        
\usepackage{stmaryrd}

\usepackage{algorithm,algpseudocode}

\begin{document}

\begin{frontmatter}

\title{On the Highly Accurate Evaluation of Mittag-Leffler Functions on $(-\infty, 0]$}
\author[First]{Kai Diethelm}
\author[First]{Komal Usman}
\address[First]{Faculty of Applied Natural Sciences and Humanities,\\
	Technical University of Applied Sciences
	Würzburg-Schweinfurt, Ignaz-Schön-Str.\ 11, 97421 Schweinfurt, Germany\\ 
	(email: kai.diethelm@thws.de, 		
	komal.usman@study.thws.de)}

\begin{abstract}
	Precise knowledge of the location of the real zeros of certain Mittag-Leffler functions has recently been found to be
	important in various applications in different fields of mathematics such as, e.g., optimization and the theory of 
	boundary value problems for certain differential equations. Typically, the real zeros close to the origin
	are particularly significant in these contexts, but sufficiently precise information about the location of these zeros is
	not available. To address this issue, we present an algorithm that
	allows to compute the function values of Mittag-Leffler functions for a broad class of parameters in the relevant 
	argument ranges with guaranteed arbitrarily high accuracy and therefore allows to find the location of the required zeros. 
	An application of our code yields precise numerical values for these zeros 
	that can be used to establish some conjectures for formulas that describe their location in analytic form.
\end{abstract}


\end{frontmatter}

\section{Introduction}
\label{sec:intro}

Using the notation
\begin{equation}
	R : [0, \infty) \to \mathbb R,
	\quad
	z \mapsto \begin{cases}
				0 & \text{ for } z = 0, \smallskip \\
				\displaystyle \frac  1 {\Gamma(z)} & \text{ for } z \in (0, \infty),
			\end{cases}
\end{equation}
for the reciprocal Gamma function with nonnegative real arguments, 
we follow \cite{GKMR2020} and express the two-parameter Mittag-Leffler function $E_{\alpha, \beta}$ for 
$\alpha \ge 1$ and $\beta \ge 0$ as 
\begin{equation}
	\label{eq:def-ml}
	E_{\alpha, \beta} (x)  
	= \sum_{k=0}^\infty \frac{x^k}{\Gamma(\alpha k + \beta)}
	= \sum_{k=0}^\infty R(\alpha k + \beta) x^k
\end{equation}
where the fraction $1/\Gamma(\alpha k + \beta)$ is, as usual, interpreted as
zero if $k = \beta = 0$ (which is the appropriate limit of the reciprocal Gamma function).
Throughout our analysis, we will freely switch between the two power series representations,
in each step always using the more convenient version.

The motivation of this paper is the question of finding the real zeros of these functions
that are closest to the origin, henceforth denoted as \emph{principal zeros}. 
Our interest in these particular zeros originates from the fact that
their location plays an important role, especially when $\alpha \in (1,2]$, 
in numerous apllications, for example when investigating 
existence and uniqueness questions for certain boundary value problems involving
fractional differential equations and in the analysis of associated numerical solution
methods \citep{CDH2024} and in the construction and implementation of some
optimization algorithms for convex objective functions that also exploit 
fractional calculus techniques \citep{CWW2023}. As we shall see below, the crucial 
ingredient required to address this matter is a tool to compute the function
values $E_{\alpha, \beta}(x)$ with $x \le 0$ very accurately. This paper is devoted
to describing such an algorithm and some of its possible applications.

\section{Construction of the Algorithm for Accurately Evaluating Mittag-Leffler Functions}
\label{sec:eval}

The main component of our root finding approach for the Mittag-Leffler functions $E_{\alpha, \beta}$ is 
an algorithm for the precise evaluation of the values of $E_{\alpha, \beta}(x)$ in the relevant ranges.
To this end, we allow the parameters $\alpha$ and $\beta$ to be in the ranges
\begin{equation}
	\label{eq:assumption1-alpha-beta}
	\alpha \in [1, \infty) \quad \text{ and } \quad \beta \in [0, \infty), 
\end{equation}
respectively. 
The algorithm will be formulated in Python and uses the arbitrary precision arithmetic
provided by the \texttt{mpmath} library \citep{mpmath} to achieve the required accuracy.

Since $R(\alpha k + \beta) \ge 0$ for all $k \in \mathbb N_0$ with equality holding if and only if $k = \beta = 0$, 
it is clear from eq.~\eqref{eq:def-ml} that $E_{\alpha, \beta}(x) > 0$ for all $x > 0$. 
Moreover, $E_{\alpha, \beta}(0) = 0$ if and only if $\beta = 0$.
We can formulate this observation in the following way:

\begin{thm}
	\label{thm:zeros-negative}
	Under the assumption~\eqref{eq:assumption1-alpha-beta}, the real zeros of the
	Mittag-Leffler function $E_{\alpha, \beta}$ are distributed as follows:
	\begin{itemize}
	\item $E_{\alpha, 0}$ has a simple zero at the origin. All other real zeros of $E_{\alpha, 0}$ 
		are located in $(-\infty, 0)$.
	\item For $\beta > 0$, all real zeros of $E_{\alpha, \beta}$ are in $(-\infty, 0)$.
	\end{itemize}
\end{thm}

We emphasize that Theorem \ref{thm:zeros-negative} does not claim that real zeros of $E_{\alpha, \beta}$ exist.
It only states something about the location of such zeros if they exist. Indeed, it is well known that there
are combinations of $\alpha$ and $\beta$ for which $E_{\alpha, \beta}$ does not possess any real zeros 
at all \citep{HAV2013}.

As indicated in the introduction, our main interest resides in the computation of the principal zero of $E_{\alpha, \beta}$
if $\alpha$ and $\beta$ are such that a principal zero exists. By Theorem \ref{thm:zeros-negative}, 
the principal zero is at the origin if and only if $\beta = 0$, so the problem can be considered to be solved
in this case. When $\beta > 0$, we conclude from Theorem \ref{thm:zeros-negative} that we must search for
the principal zero in the interval $(-\infty, 0)$. 
For this reason, our algorithm will be designed to handle only the evaluation of $E_{\alpha, \beta}(x)$ 
with $x \le 0$. This limitation allows us to exploit the specific properties of the Mittag-Leffler
function's power series expansion in this case, thus permitting a rigorous proof of the algorithm's accuracy.
If one is interested in the evaluation of $E_{\alpha, \beta}(x)$ for $x > 0$ or even for 
$x \in \mathbb C \setminus \mathbb R$, one may use, e.g., the codes designed by \cite{Ga2015},
\cite{GLL2002} or \cite{McLean2021}.

Our algorithm is based on the following truncation of the power series given in eq.~\eqref{eq:def-ml}.

\begin{thm}
	\label{thm:trunc}
	Let $\alpha \ge 1$, $\beta \ge 0$, $x \in (-\infty, 0)$, 
	and $K_0 = 1 + \lfloor \alpha^{-1}  \max \{ 1-\beta, |x|^{1/\alpha} \} \rfloor$. 
	Then, for each $K \ge K_0$, we have
	\[
		E_{\alpha, \beta} (x) = \sum_{k=0}^K \frac{x^k}{\Gamma(\alpha k + \beta)} + \delta_K
	\]
	with
	\[
		|\delta_K| \le \frac{|x|^{K+1}}{\Gamma(\alpha (K+1) + \beta)}.
	\]
	The sequence $(|\delta_K|)_{K = K_0}^\infty$ is strictly decreasing 
	and con\-verges to zero. 
\end{thm}

For the proof, we shall use the following auxiliary result:

\begin{lem}
	\label{lem:gautschi}
	Let $z > 0$ and $s \ge 2$. Then,
	\begin{equation}
		\label{eq:gautschi}
		\frac{\Gamma(z+1)}{\Gamma(z+s)} \le \left( z - \frac 1 2 + \sqrt{ s + \frac 1 4} \right)^{1-s}.
	\end{equation}
\end{lem}

\begin{pf}
	For $s = 2$, the functional equation for the Gamma function implies
	$\Gamma(z+s) = \Gamma(z+2) = (z+1) \Gamma(z+1)$ which immediately 
	shows that equality holds in \eqref{eq:gautschi}. For $s > 2$ and $z > 0$, the strict inequality has been shown by
	\citet[Theorem 2.1]{GLP1998}.
\end{pf}

\begin{pf*}{\bf Proof of Theorem \ref{thm:trunc}.}
	For $k = 0, 1, \ldots$, we set $a_k = R(\alpha k + \beta) |x|^k$. Then, 
	\begin{equation}
		\label{eq:proof-trunc1}
		E_{\alpha, \beta}(x) = \sum_{k=0}^\infty (-1)^k a_k.
	\end{equation}
	Since $R(\alpha k + \beta) > 0$ for all $k \in \mathbb N$, it is clear that $a_k > 0$ for all $k \ge 1$
	and hence the summands $(-1)^k a_k$ in eq.~\eqref{eq:proof-trunc1}
	alternate between being strictly positive and strictly negative. (Note that $a_0 = 0$ when $\beta = 0$;  
	if $\beta > 0$ then $a_0 > 0$ too.) As the convergence of the power series expansion of $E_{\alpha, \beta}(x)$
	for all $x \in \mathbb C$ is well known \citep{GKMR2020}, we also note that $\lim_{k \to \infty} a_k = 0$.
	
	Moreover, by definition of $K_0$, we have that $K_0 \ge 1 + \lfloor (1-\beta)/\alpha \rfloor > (1-\beta)/\alpha$.
	Therefore, we see for $k \ge K_0$ that $z := \alpha k + \beta - 1 > 0$.
	Hence we may use Lemma \ref{lem:gautschi} with this value of $z$ and
	$s = 1 + \alpha \ge 2$ to conclude that
	\begin{align*}
		\frac {a_{k+1}}{a_k} 
		&= |x| \frac{\Gamma(\alpha k + \beta)}{\Gamma(\alpha k + \alpha + \beta)}
		\le |x| \left( \! \alpha k \! + \! \beta \! - \! \frac 3 2 \! + \! \sqrt{ \alpha \! + \! \frac 5 4}  \right)^{-\alpha} \\
		& \le |x| \left( \alpha k \right)^{-\alpha} \le |x| (\alpha K_0)^{-\alpha} 
		< 1 
	\end{align*}
	where the last inequality follows because $K_0 > \alpha^{-1} |x|^{1/\alpha}$ by definition.
	Hence, the sequence $(a_k)_{k = {K_0}}^\infty$ is not only positive and convergent with limit zero
	but also strictly decreasing, and the claims follow from the classical Leibniz convergence criterion for 
	alternating series.~\qed
\end{pf*}

Theorem \ref{thm:trunc} demonstrates that we can always approximate $E_{\alpha, \beta}(x)$ for the
values of $\alpha$, $\beta$ and $x$ that are relevant in our context up to any desired accuracy by truncating
the series expansion after a suitable number of terms.
However, this line of thought does not take into account that,
in practice, the computation of the required values of the individual parts of the truncated series 
is also subject to rounding errors.
Thus, in order to obatin a fully complete error analysis, we must incorporate these effects as well. This is the goal 
of the following result.

\begin{thm}
	\label{thm:complete}
	Let $\alpha$, $\beta$, $x$ and $K_0$ be as in Theorem \ref{thm:trunc}, let 
	$\varepsilon_1, \varepsilon_2, \varepsilon_3, \varepsilon_4 > 0$
	and let $K \ge K_0$ be such that
	\[
		\frac{|x|^{K+1}}{\Gamma(\alpha (K+1) + \beta)} \le \varepsilon_1.
	\]
	Moreover, assume that we have an implementation $\tilde R$ of the reciprocal Gamma function
	that is guaranteed to satisfy the error bound
	\[
		\left| R (z) - \tilde R(z) \right| \le \varepsilon_2
	\]
	for all $z \ge 0$ that can be represented exactly in the given computer arithmetic and that
	we can represent both $\alpha$ and $\beta$ in the given arithmetic 
	by approximate values $\tilde \alpha$ and $\tilde \beta$, respectively, such that the
	corresponding absolute errors are bounded by $\varepsilon_3$.
	Finally, let the given finite precision arithmetic be such that
	we can approximate the expression $x^k$ by some $\tilde p_k(x)$ with 
	\[
		| x^k - \tilde p_k(x) | \le \varepsilon_4
		\quad \text{ for all } k = 0, 1, \ldots, K.
	\]
	Then, we can construct an algorithm that evaluates an approximation $\tilde E_{\alpha, \beta}(x)$
	for $E_{\alpha, \beta}(x)$ such that
	\begin{align*}
		\left | E_{\alpha, \beta}(x) - \tilde E_{\alpha, \beta}(x) \right|
		& \le \varepsilon_1 + t_K(x) \varepsilon_2 + \frac 6 5 u_K(x) \varepsilon_3 \\
		& \phantom{\le} \quad {} 
			+ \left( \frac 8 7 + \varepsilon_2 \right)(K+1) \varepsilon_4 
	\end{align*}
	where
	\begin{align*}
		t_K(x) &= \begin{cases} 
				\displaystyle \frac{\left| 1 - |x|^{K+1} \right|}{1+x} & \text{ if } x \ne -1, \smallskip \\
				K+1 & \text{ if } x = -1
			\end{cases} \\
	\intertext{and}
		u_K(x) &= \begin{cases} 
				\displaystyle \frac{1}{(1+x)^2} \Big| 1 - (K+2) |x|^{K+1} & \\
					\qquad \qquad \quad + (K+1) |x|^{K+2} \Big|
					& \text{ if } x \ne -1, \smallskip \\
				\displaystyle \frac 12 (K+1)(K+2) & \text{ if } x = -1.
			\end{cases}
	\end{align*}
\end{thm}

A direct application of this result leads to the pseudocode version of the algorithm
stated in Algorithm \ref{alg1}.

\begin{algorithm}
	\caption{\label{alg1}Pseudocode version of high accuracy algorithm for evaluation of 
					Mittag-Leffler functions on the negative half-line.}
	\begin{algorithmic}[1]
	\Procedure{MittagLeffler}{$\alpha$, $\beta$, $z$}
	\State compute $K_0(\alpha, \beta, z)$ as stated in Theorem \ref{thm:trunc}
	\State set $N \gets K_0(\alpha, \beta, z)$
	\While {$|z|^{N+1} / \Gamma(\alpha (N+1) + \beta) > \varepsilon_1$}
		\State set $N \gets N+1$
	\EndWhile
	\State set $E \gets 0$
	\For {$k = N, N-1, N-2, \ldots, 0$}
		\State set $E \gets E + z^k / \Gamma(\alpha k + \beta)$
	\EndFor
	\State return $E$
	\EndProcedure
	\end{algorithmic}
\end{algorithm}

To guarantee the required accuracy of the final result, it is of course necessary to evalaute the intermediate
expressions like $z^k$ and $\Gamma(\alpha k + \beta)$ and to perform the associated operations 
with a sufficiently large number of decimal digits, e.g.\ with the help of Python's \texttt{mpmath} module
\citep{mpmath}. We have provided a corresponding implementation \citep{DU:code}.

The proof of Theorem \ref{thm:complete} requires the following bound for the derivative of the reciprocal Gamma function.

\begin{lem}
	\label{lem:rstrich}
	For all $z \ge 0$, we have that $|R'(z)| \le 6/5$.
\end{lem}

\begin{figure}[htb]
	\centering
	\includegraphics[width=0.6\columnwidth]{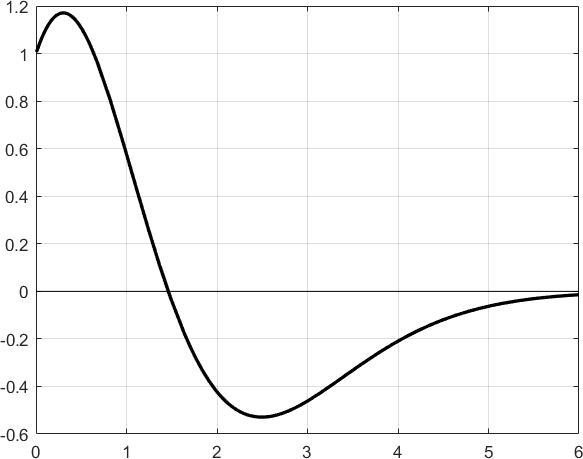}
	\caption{\label{fig:rstrich} Plot of $R'(z)$ vs.\ $z$ for $z \in [0, 6]$.}
\end{figure}

At this point, we shall only motivate the statement of Lemma \ref{lem:rstrich} by showing a plot of the graph of $R'$,
see Figure~\ref{fig:rstrich}. The rigorous proof is rather technical. We therefore relegate it to Appendix \ref{sec:proof-rstrich}.
Note that the graph shown in Figure \ref{fig:rstrich} indicates that the bound $6/5$ overestimates the true maximum
of $|R'|$ only by a very small amount.

\begin{pf*}{\bf Proof of Theorem \ref{thm:complete}.}
	Given the data $x$, $\alpha$ and $\beta$ and having chosen the parameter $K$ according to the
	requirements of the hypotheses, our algorithm takes the form
	\[
		\tilde E_{\alpha, \beta}(x) = \sum_{k=0}^K \tilde R(\tilde \alpha k + \tilde \beta) \tilde p_k(x)
	\]
	where $\tilde \alpha$ and $\tilde \beta$ are the approximations for $\alpha$ and $\beta$, $\tilde R$ is the 
	implementation of the reciprocal Gamma function, and $\tilde p_k(x)$ is the approximate value for $x^k$ 
	that we can compute by assumption. We then see that
	\begin{multline*}
		\left | E_{\alpha, \beta}(x) - \tilde E_{\alpha, \beta}(x) \right| \\
		 = \left | \sum_{k=0}^K \left( R(\alpha k + \beta) x^k - \tilde R(\tilde \alpha k + \tilde \beta) \tilde p_k(x) \right)
				+ \delta_K \right|
	\end{multline*}
	where $\delta_K$ is as in Theorem \ref{thm:trunc}. In view of our assumptions and Theorem \ref{thm:trunc}, 
	we see that $|\delta_K| \le \varepsilon_1$. Hence,
	\begin{multline}
		\label{eq:proof-complete1}
		\left | E_{\alpha, \beta}(x) - \tilde E_{\alpha, \beta}(x) \right| \\
		\le \varepsilon_1 + \sum_{k=0}^K \left| R(\alpha k + \beta) x^k - \tilde R(\tilde \alpha k + \tilde \beta) \tilde p_k(x) \right|.
	\end{multline}
	Moreover, 
	\begin{align}
		\nonumber
		 \MoveEqLeft{\left| R(\alpha k + \beta) x^k - \tilde R(\tilde \alpha k + \tilde \beta) \tilde p_k(x) \right|} \\
		 & \le  \left| R(\alpha k + \beta) - R(\tilde \alpha k + \tilde \beta) \right|  \cdot |x|^k 
		 	\label{eq:proof-complete2}\\
		&  \nonumber
		 	\qquad {} + \left| R(\tilde \alpha k + \tilde \beta) - \tilde R(\tilde \alpha k + \tilde \beta) \right| \cdot |x|^k  \\
		&  \nonumber
			\qquad {} + \left| \tilde R(\tilde \alpha k + \tilde \beta) \right| \cdot \left | x^k - \tilde p_k(x) \right| .
	\end{align}
	We estimate the summands on the right-hand side of eq.~\eqref{eq:proof-complete2} separately and obtain
	\begin{align}
		\label{eq:proof-complete3}
		\MoveEqLeft {\left| R(\alpha k + \beta) - R(\tilde \alpha k + \tilde \beta) \right|  \cdot |x|^k } \\
		\nonumber
		& \le  | \alpha k \! + \! \beta \! - \! \tilde \alpha k \! - \! \tilde \beta | \sup_{z \ge 0} |R'(z)| \cdot |x|^k
			\le (k \! + \! 1) \varepsilon_3 \frac 6 5 |x|^k
	\end{align}
	by the mean value theorem of differential calculus and Lemma \ref{lem:rstrich},
	\begin{equation}
		\label{eq:proof-complete4}
		\left| R(\tilde \alpha k + \tilde \beta) - \tilde R(\tilde \alpha k + \tilde \beta) \right| \cdot |x|^k
		\le \varepsilon_2 |x|^k
	\end{equation}
	by our assumption on the implementation of the reciprocal Gamma function, and
	\begin{equation}
		\label{eq:proof-complete5}
		\left| \tilde R(\tilde \alpha k + \tilde \beta) \right| \cdot \left | x^k - \tilde p_k(x) \right| 
		\le \sup_{z \ge 0} |\tilde R(z) | \cdot \varepsilon_4 
	\end{equation}
	by assumption. Noticing that, by definition of $\tilde R$, 
	\[
		\sup_{z \ge 0} |\tilde R(z) |  \le \sup_{z \ge 0} |R(z) | + \varepsilon_2
	\]
	and recalling that 
	\[
		\sup_{z \ge 0} |R(z) | = \sup_{z \ge 0} R(z)  =\frac 1 {\inf_{z \ge 0} \Gamma(z)} = \frac 1 {0.8856\ldots}
		\le \frac 8 7
	\]
	\citep[p.~259]{AS1972}, 
	eq.~\eqref{eq:proof-complete5} implies
	\begin{equation}
		\label{eq:proof-complete6}
		\left| \tilde R(\tilde \alpha k + \tilde \beta) \right| \cdot \left | x^k - \tilde p_k(x) \right| 
		\le \left( \frac 8 7 + \varepsilon_2 \right)  \varepsilon_4 .
	\end{equation}
	Combining eqs.~\eqref{eq:proof-complete1}, \eqref{eq:proof-complete2}, \eqref{eq:proof-complete3}, 
	\eqref{eq:proof-complete4} and \eqref{eq:proof-complete6},  we obtain
	\begin{multline}
		\left | E_{\alpha, \beta}(x) - \tilde E_{\alpha, \beta}(x) \right| 
		\le \varepsilon_1 + \frac 6 5 \varepsilon_3 \sum_{k=0}^K (k+1)  |x|^k \\
		\nonumber
			+ \! \varepsilon_2 \sum_{k=0}^K  |x|^k + \! \sum_{k=0}^K  \left( \frac 8 7 \! + \! \varepsilon_2 \! \right) \! \varepsilon_4 .
	\end{multline}
	The desired result then follows in view of the well known relations
	\[
		 \sum_{k=0}^K  |x|^k = t_K(x)
		 \quad \text{ and } \quad
		 \sum_{k=0}^K (k+1)  |x|^k = u_K(x)
	\]
	\citep[Formulas 0.112 and 0.113]{GR2007}.
\end{pf*}

\section{Applications and Numerical Results}
\label{sec:zero}

We now present some applications of our algorithm.

\subsection{The Existence of Real Zeros of $E_{\alpha, 2}$ With $\alpha \in (1,2)$}
\label{subs:ex-zero-beta2}

The principal zeros of $E_{\alpha, 2}$ play a role in the context of boundary value problems
for certain fractional differential equation \citep{CDH2024}. The following result follows from 
\citet[Theorem 6.1.5]{PopSed} (see also \citet{Popov2006}).

\begin{thm}
	\label{thm:popov}
	There exists some $\tilde \alpha \in (1.55, 1.636)$ such that $E_{\alpha, 2}$ possesses a real 
	zero if and only if $\alpha \ge \tilde \alpha$.
\end{thm}

Our numerical algorithm allows us to  
tighten one of the bounds for the threshold $\tilde \alpha$:

\begin{thm}
	\label{thm:tildealpha}
	The value $\tilde \alpha$ from Theorem \ref{thm:popov} satisfies
	$\tilde \alpha < 1.59911520635 =: \alpha^*$.
\end{thm}

\begin{figure}[htb]
	\centering
	\includegraphics[width=0.9\columnwidth]{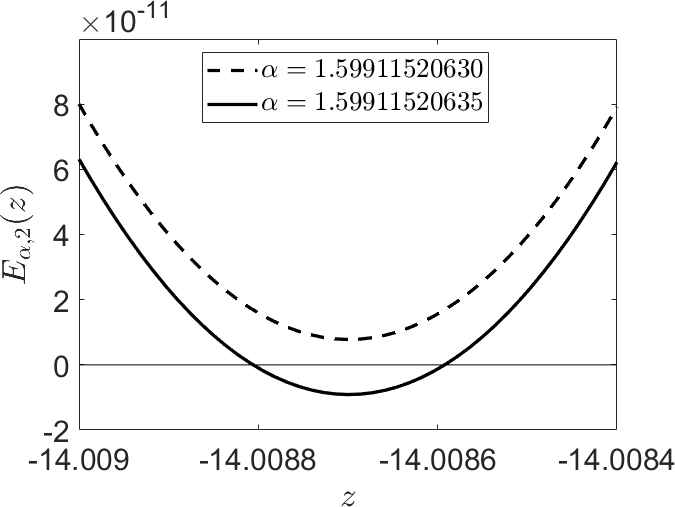}
	\caption{\label{fig:popov} Plot of $E_{\alpha, 2}(z)$ vs.\ $z$ for $z$ near $-14.0087$ and 
		$\alpha \in \{ \alpha_*, \alpha^* \}$.}
\end{figure}

Figure \ref{fig:popov} illustrates this result by showing the graphs of $E_{\alpha, 2}$
for two values of $\alpha$ in the critical range. Moreover, it gives rise to the follwoing conjecture:

\begin{conj}
	\label{conj:tildealpha}
	The value $\tilde \alpha$ from Theorem \ref{thm:popov} satisfies
	$\tilde \alpha > 1.59911520630 =: \alpha_*$.
\end{conj}

\begin{figure}[htb]
	\centering
	\includegraphics[width=0.9\columnwidth]{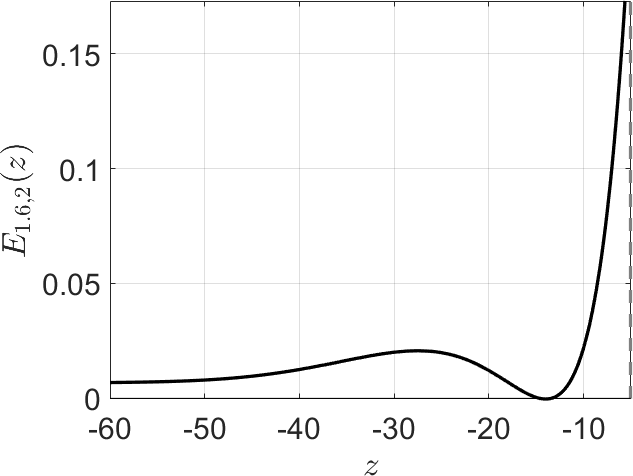}
	\caption{\label{fig:e} Overview of graph of $E_{1.6, 2}(z)$ vs.\ $z$ for a large range of $z$.
		With this zoom factor, the graph is visually indistinguishable from the graph of $E_{\alpha_*,2}$.}
\end{figure}

\begin{pf*}
	{\bf Proof of Theorem \ref{thm:tildealpha}.}
	Using 400 decimal digits in the calculation and the requirement that $\varepsilon_1 < 10^{-100}$,
	a numerical calculation with our algorithm yields 
	\[
		E_{\alpha^*, 2} (-14.0087) = -9.121216294095 \cdot 10^{-12}.
	\]
	A careful analysis of the error as given in Theorem \ref{thm:complete} reveals that
	these parameter settings lead to $K = 68$, $t_K(-14.0087) \approx 10^{78}$,
	$u_K(-14.0087) \approx 6 \cdot 10^{79}$, $\varepsilon_2 < 10^{-100}$,
	$\varepsilon_3 \approx 10^{-400}$ and $\varepsilon_4 \approx 10^{-320}$.
	Therefore, by Theorem \ref{thm:complete}, the absolute error of this computed value
	is bounded in modulus by $10^{-21}$. Hence, we can be sure that the function value 
	$E_{\alpha^*, 2} (-14.0087)$ is negative.
	Since $E_{\alpha^*, 2} (0) = 1 > 0$, it is clear
	that $E_{\alpha^*, 2}$ has at least one zero in the interval $(-14.0087, 0)$,
	and so $\tilde \alpha < \alpha^*$.
	\qed
\end{pf*}

To motivate Conjecture \ref{conj:tildealpha}, we first recall that, for $\alpha \in (1.55, 1.63)$, 
all real zeros of the function $E_{\alpha, 2}$ (if they exist at all) must lie in the interval 
$(-32, -3)$ \citep[Theorem 6.1.5, part (3)]{PopSed}. Figure \ref{fig:e} then indicates
that the function $E_{\alpha_*, 2}$ may have zeros near $z = -14$ but nowhere else.
In the neighbourhood of $-14$, we can argue rather rigorously as follows:
With a similar calculation as in the proof of Theorem \ref{thm:tildealpha} and 
setting $\hat x = -14.008699$, we can see that 
\[
	E_{\alpha_*, 2} (\hat x) = 7.778\ldots \cdot 10^{-12} > 0.
\]
Moreover, using a general result from \citet[eq.~(4.3.2)]{GKMR2020}, we can compute
\[
	E'_{\alpha_*, 2} (\hat x) = 4.08\ldots \cdot 10^{-11} >0.
\]
Therefore, the tangent to $E_{\alpha_*, 2}$ at $\hat x$ intersects the horizon\-tal axis at
$x_* = -14.19915555\ldots$. At this point, we have
\[
	E_{\alpha_*, 2} (x_*) = 2.8 \ldots \cdot 10^{-5} > 0
\]
and
\[
	E'_{\alpha_*, 2} (x_*) = -2.9 \ldots \cdot 10^{-4} < 0
\]
Consequently, $E_{\alpha_*, 2}$ must have a local minimum $m$ in the interval $(\hat x, x_*)$.
In view of the convexity of the function in this range (see Fig.~\ref{fig:popov}), its graph is above the graph of its tangent, and the
latter is above the horizontal axis in this interval. Therefore, we see that $E_{\alpha_*, 2}(m) > 0$.
This indicates that Conjecture \ref{conj:tildealpha} is true.

\subsection{The Location of the Principal Zeros of $E_{\alpha,\beta}$ for $\alpha \in (1,2]$ and $\beta \in \{1, \alpha, 2\}$}
\vskip-0.6em

As another application of our algorithm, we now discuss where the principal zero $p_{\alpha, \beta}$ of 
the Mittag-Leffler function $E_{\alpha, \beta}$, i.e.\ the real zero of $E_{\alpha, \beta}$ that is closest to the origin,
 is located in the cases that are relevant for the
applications mentioned in Section \ref{sec:intro}, i.e.\ for $\alpha \in (1,2]$ and $\beta \in \{1, \alpha, 2\}$.
In all these cases, we can combine our Mittag-Leffler function evaluation algorithm with a bisection method to find
$p_{\alpha, \beta}$. 
A comparison of our findings with known results yields interesting new insight.

We begin with the case $\beta = 2$. From Subsection \ref{subs:ex-zero-beta2}, we know that real solutions 
exist only for $\alpha \ge \alpha^* \approx 1.5991$. For a part of this range, bounds for the location of the 
principal zero are known from \citet[Theorem 4]{Popov2006}:

\begin{thm}
	\label{thm:popov4}
	For all $\alpha \in [1.9, 2]$, we have that
	\[
		\pi^\alpha \le
			\left( \frac{\pi \left( \frac 1 \alpha + \frac 1 2 \right)}{\sin \frac \pi \alpha} \right)^\alpha
			\le \left | p_{\alpha, 2} \right| 
			\le \left( \frac{2 \pi / \alpha}{\sin \frac \pi \alpha} \right)^\alpha
			\le \pi^2.
	\]
\end{thm}
\vskip-0.6em

The numerical results visualized in Figure \ref{fig:popov-bounds-2}
give rise to the following conjectures:

\begin{figure}[htb]
	\centering
	\includegraphics[width=0.9\columnwidth]{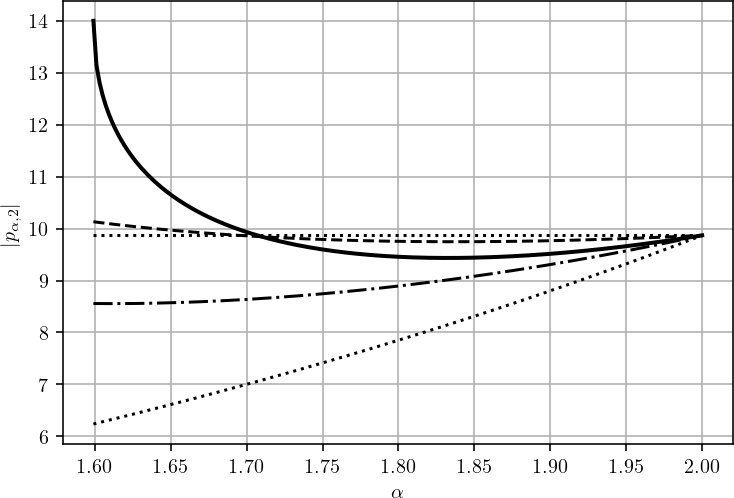}
	\caption{\label{fig:popov-bounds-2} Plot of $|p_{\alpha, 2}|$ (the absolute value of the first real zero of $E_{\alpha,2}$) vs.\ $\alpha$
		(continuous line) and the associated bounds from Theorem \ref{thm:popov4}. The two dotted lines represent the weaker
		bounds $\pi^2$ and $\pi^\alpha$, respectively; the dashed line shows the stronger upper bound and the
		dash-dotted line is the stronger lower bound.}
\end{figure}

\begin{conj}
	\begin{itemize}
	\item The lower bounds stated in Theorem \ref{thm:popov4} are valid for all $\alpha \in [\tilde \alpha, 2]$, 
		but at least for $\alpha \le 1.8$, they strongly underestimate the true values of $|p_{\alpha, 2}|$.
	\item The upper bounds stated in Theorem \ref{thm:popov4} are valid only when $\alpha$ is in a strict subset 
		of $[\tilde \alpha, 2]$.
	\item The value of $p_{\alpha, 2}$ does not depend on $\alpha$ monotonically.
	\end{itemize}
\end{conj}

For the case $\beta = \alpha$, we have the following qualitative results, see
\citet{HAV2013} and \citet{EloeLi2026}:
\begin{thm}
	\label{thm:bounds-alpha}
	\begin{itemize}
	\item $p_{\alpha,\alpha}$ exists for all $\alpha \in (1,2]$. 
	\item $p_{\alpha,\alpha}$ does not depend on $\alpha$ monotonically.
	\item $\lim_{\alpha \to 2-} |p_{\alpha,\alpha}| = \pi^2$.
	\item $\lim_{\alpha \to 1+} |p_{\alpha,\alpha}| = \infty$.
	\end{itemize}
\end{thm}

Similarly, when $\beta = 1$, the following facts are known from
\citet{HAV2013} and \citet{EloeLi2025}:
\begin{thm}
	\label{thm:bounds-1}
	\begin{itemize}
	\item $p_{\alpha,1}$ exists for all $\alpha \in (1,2]$. 
	\item $p_{\alpha,1}$ does not depend on $\alpha$ monotonically.
	\item $|p_{2,1}| = \pi^2/4$.
	\item $\lim_{\alpha \to 1+} |p_{\alpha,1}| = \infty$.
	\item $|p_{\alpha, 1}| \le |p_{\alpha, \alpha}|$ for all $\alpha \in (1,2]$. 
	\end{itemize}
\end{thm}

\begin{figure}[htb]
	\centering
	\includegraphics[width=0.9\columnwidth]{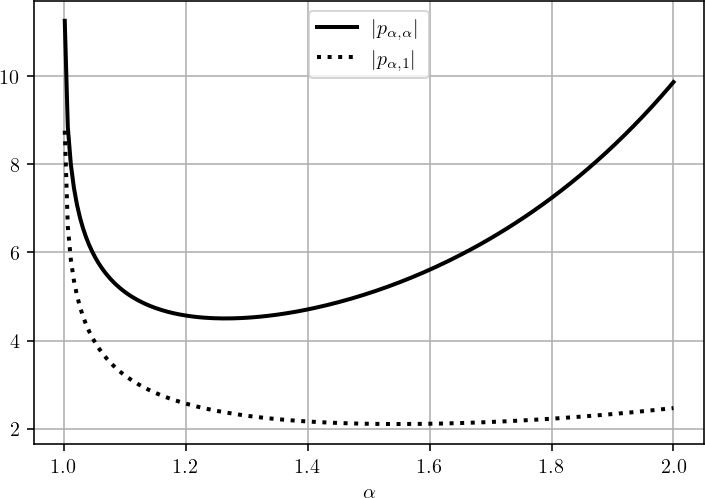}
	\caption{\label{fig:popov-bounds-alpha} Plot of $|p_{\alpha, \alpha}|$
			and $|p_{\alpha, 1}|$ vs.\ $\alpha$.}
\end{figure}

Our numerical method allows us to provide some quanti\-tative results
associated to Theorems \ref{thm:bounds-alpha} and \ref{thm:bounds-1}
that we can summarize in Figure \ref{fig:popov-bounds-alpha}. We intend to 
provide rigorous bounds for $|p_{\alpha, \beta}|$ ($\beta \in \{ 1, \alpha ,2\}$)
that correspond to these numerical results in a forthcoming paper.

\section{Conclusion}

It is well known that the real zeros of Mittag-Leffler functions are located on the negative half-line, 
but exact information about their positions is not readily available, especially for the zeros nearest
to the origin. However, knowledge of these zeros is relevant in multiple applications. Here we have 
developed numerical algorihm that can be used to evaluate the Mittag-Leffler functions and to determine
the location of their zeros with an arbitrary precision. This algorithm can help provide important insight
into the properties of the Mittag-Leffler functions. Some initial statements in this context are explicitly given;
more results will the discussed in our future work.

\appendix

\section{Proof of Lemma \ref{lem:rstrich}}
\label{sec:proof-rstrich}

We now prove Lemma \ref{lem:rstrich}, i.e.\ we show that $|R'(z)| \le 6/5$ for all $z \ge 0$.

Clearly, using the standard convention $\psi(z) = \Gamma'(z) / \Gamma(z)$ to denote the 
Digamma function \cite[\S~6.3]{AS1972}, we have that
\begin{equation}
	\label{eq:rstrich-psi}
	R'(z) =  \left (  \frac 1 {\Gamma}  \right) '  (z)  =  - \frac{\Gamma'(z)}{(\Gamma(z))^2} 
		 =  - \frac{\psi(z)}{\Gamma(z)} .
\end{equation}
Our approach is based on distinguishing a number of cases. To formulate the required case distinctions,
we recall from \citet[p.~259]{AS1972} that there exists a uniquely determined number 
$x_0 > 0$ such that the Gamma function is 
strictly decreasing on $(0, x_0)$ and strictly increasing on $(x_0, \infty)$. In other words, $x_0$ is the unique 
zero of $\Gamma'$, and therefore also the unique zero of $\psi$ and of $R'$, in $(0, \infty)$. 
It is well known \cite[p.~259]{AS1972} that
\begin{equation}
	\label{eq:gamma-extremum}
	x_0 = 1.46163\ldots
	\quad \mbox{ and } \quad
	\Gamma(x_0) = 0.88560\ldots
\end{equation}
In our proof, we shall repeatedly make use of the functional equations for the Gamma and the Digamma function,
respectively, viz.\
\begin{equation}
	\label{eq:functional}
	z \Gamma(z) = \Gamma(z+1) 
	\quad \mbox{ and } \quad
	\psi(z+1) = \psi(z) + \frac 1 z
\end{equation}
for $z > 0$ \citep[eqs.~(6.1.15) and~(6.3.5)]{AS1972}
and the inequality
\begin{align}
	\label{eq:alzer}
	\psi(z) & < \ln z 
	\quad \mbox{ for } z > 0.
\end{align}
see \citet[eq.~(2.2)]{Alzer1997}.

\subsection*{The case $z \ge x_0$.}
In our first case, $z \ge x_0$, we see that $\psi(z) \ge 0$ and $\Gamma(z) \ge 0$ because of the definition of $x_0$.
Then, recalling eqs.~\eqref{eq:rstrich-psi}, \eqref{eq:alzer}, the first equation in \eqref{eq:functional}
and the fact that $x_0$ is the global minimum point of $\Gamma$, we find that
\[
	| R'(z) |  
	 = \frac{\psi(z)}{\Gamma(z)} 
		\le \frac{\ln z}{(z-1) \Gamma(z-1)} 
		\le \frac{\ln z}{(z-1) \Gamma(x_0)}. 
\]
It is easy to see that the function $z \mapsto (\ln z) / (z-1)$ monotonically decreases on $(1, \infty)$. It thus follows
in our case $z \ge x_0$ that
\[
	| R'(z) |  \le  \frac{\ln x_0}{(x_0 - 1) \Gamma(x_0)} \le \frac{\ln 1.47}{0.46 \cdot 0.88} = 0.9517\ldots
\]
because of \eqref{eq:gamma-extremum}. This proves $|R'(z)| \le 6/5$ for $z \ge x_0$.

\subsection*{The case $z < x_0$.}

For these values of $z$, we know by definition of $x_0$ that $\psi(z) < 0$, so
\begin{equation}
	\label{eq:rfunc}
	| R'(z) | 
	 = - \frac{\psi(z)}{\Gamma(z)} = \frac{\frac 1 z - \psi(z+1)}{\Gamma(z+1)/z} 
		= \frac{1 - z \psi(z+1)}{\Gamma(z+1)} 
\end{equation}
in view of the functional equations~\eqref{eq:functional}. We estimate this quantity
for a number of sub-cases. A crucial point is this context is that, by differentiating the series expansion 
of $\psi$ given in \citet[eq.~(6.3.16)]{AS1972}, it is evident that $\psi'(z) > 0$ and $\psi''(z) < 0$ for all 
$z > 0$, so $\psi$ is monotonically increasing and concave.

\paragraph*{The sub-case $0 < z \le 1/2$.} 
By the concavity of $\psi$, the graph of $z \mapsto \psi(z+1)$ lies above the secant
connecting $(0, \psi(1))$ and $(1/2, \psi(3/2))$. Taking into account $\psi(1) = -\gamma$ 
and $\psi(3/2) = 2 - 2 \ln 2 - \gamma$ \citep[eqs.~(6.3.2) and (6.3.4)]{AS1972} where $\gamma = 0.57721566\ldots$
denotes the Euler-Mascheroni constant \cite[\S~6.1.3]{AS1972}, this yields 
\[
	\psi (z+1) \ge -\gamma +m_1 z
\]
for all $z \in [0,1/2]$ where $m_1 = 4 - 4 \ln 2 > 1.2272$. Therefore,
\begin{equation}
	\label{eq:quadbound}
	1 - z \psi (z+1) \le 1+\gamma z - m_1 z^2.
\end{equation}
The quadratic polynomial on the right-hand side attains its maximum value $1 + \gamma^2 / (4 m_1)$
at $z = \gamma / (2 m_1) \approx 0.235$
which is inside of our interval of interest. Therefore,
\[
	1 - z \psi (z+1) \le 1 + \gamma^2 / (4 m_1) \le 1.0679.
\]

For $z \le 0.35$, we can then see by \eqref{eq:rfunc} and the monotonic decrease of $\Gamma$ that
\[
	| R'(z) | \le \frac{1.0679}{\Gamma(z+1)} \le \frac{1.0679}{\Gamma(1.35)} \le \frac{1.0679}{0.8911} < 1.1985 < \frac 6 5.
\]

On the other hand, if $0.35 < z \le 1/2$, the estimate from \eqref{eq:quadbound}
remains valid but, as seen above, the right-hand side attains its maximum outside of this interval
and so is monotonically decreasing in its inside. Hence,
\[
	1 - z \psi (z+1) \le 1 + 0.35 \gamma - 0.35^2 m_1 < 1.0518 
\]
and so 
\begin{align*}
	|R'(x)| 
	&< \frac{1.0518}{\Gamma(z+1)} < \frac {1.0518}{\min_{z > 0} \Gamma(z)} 
	= \frac {1.0518} {\Gamma(x_0)} \\
	& < \frac {1.0518} {0.88} < 1.1952 < \frac{6}{5}.
\end{align*}

\paragraph*{The sub-case $1/2 \le z \le x_0$.} 
By the monotonicity of $\psi$, we find for this range of $z$ that
\[
	\psi(z+1) \ge \psi(3/2) = 2 - 2 \ln 2 - \gamma > 0.0363 > 0
\]
and so
\[
	1 - z \psi(z+1) < 1.
\]
In combination with \eqref{eq:rfunc}, this yields for $z \in [1/2, x_0]$
\[
	| R'(z) |  < \frac 1 {\Gamma(z+1)} < \frac 1 {\min_{z > 0} \Gamma(z)} = \frac 1 {\Gamma(x_0)} < \frac 1 {0.88} < \frac 6 5. 
\]

This completes the proof of Lemma \ref{lem:rstrich}.~\qed

\section*{DECLARATION OF GENERATIVE AI AND AI-ASSISTED TECHNOLOGIES IN THE WRITING PROCESS}
During the preparation of this work the authors neither used generative AI nor AI-assisted technologies. 
The authors take full responsibility for the content of the publication.

\bibliography{zeros_ML_num}

\begin{thebibliography}{17}
\providecommand{\natexlab}[1]{#1}
\providecommand{\url}[1]{\texttt{#1}}
\providecommand{\urlprefix}{URL }
\expandafter\ifx\csname urlstyle\endcsname\relax
  \providecommand{\doi}[1]{doi:\discretionary{}{}{}#1}\else
  \providecommand{\doi}{doi:\discretionary{}{}{}\begingroup
  \urlstyle{rm}\Url}\fi

\bibitem[{Abramowitz and Stegun(1972)}]{AS1972}
Abramowitz, M. and Stegun, I.A. (eds.) (1972).
\newblock \emph{Handbook of Mathematical Functions}.
\newblock National Bureau of Standards, Washington.
\newblock 10th printing, with corrections.

\bibitem[{Alzer(1997)}]{Alzer1997}
Alzer, H. (1997).
\newblock On some inequalities for the {Gamma} and {Psi} functions.
\newblock \emph{Math. Comput.}, 66, 373--389.

\bibitem[{Chaudhary et~al.(2024)Chaudhary, Diethelm, and
  Hashemishahraki}]{CDH2024}
Chaudhary, R., Diethelm, K., and Hashemishahraki, S. (2024).
\newblock On the separation of solutions to fractional differential equations
  of order $\alpha \in (1,2)$.
\newblock \emph{Appl. Numer. Math.}, 203, 84--96.
\newblock \doi{10.1016/j.apnum.2024.05.020}.

\bibitem[{Chen et~al.(2023)Chen, Wang, and Wang}]{CWW2023}
Chen, Y., Wang, F., and Wang, B. (2023).
\newblock Fixed-time convergence in continuous-time optimization: A fractional
  approach.
\newblock \emph{IEEE Control Systems Letters}, 7, 631--636.
\newblock \doi{10.1109/LCSYS.2022.3213745}.

\bibitem[{Diethelm and Usman(2026)}]{DU:code}
Diethelm, K. and Usman, K. (2026).
\newblock A {Python} code for the highly accurate evaluation of
  {Mittag-Leffler} functions on the negative half-line.
\newblock \emph{Zenodo}, Record \# 24781445.
\newblock \doi{10.5281/zenodo.24781445}.
\newblock Version 1.0.

\bibitem[{Eloe and Li(2025)}]{EloeLi2025}
Eloe, P.W. and Li, Y. (2025).
\newblock On the first root of two-parametric {Mittag-Leffler} functions: a
  functional perspective.
\newblock \emph{Integral Transforms Spec. Funct.}, 36, 776--806.

\bibitem[{Eloe and Li(2026)}]{EloeLi2026}
Eloe, P.W. and Li, Y. (2026).
\newblock On the first zeros of the {Mittag-Leffler} function $E_{\alpha,
  \alpha}(z)$ for $\alpha > 1$.
\newblock \emph{Trans. Am. Math. Soc.}, 379, 4191--4220.

\bibitem[{Garrappa(2015)}]{Ga2015}
Garrappa, R. (2015).
\newblock Numerical evaluation of two and three parameter {Mittag}-{Leffler}
  functions.
\newblock \emph{SIAM J. Numer. Anal.}, 53, 1350--1369.
\newblock \doi{10.1137/140971191}.

\bibitem[{Giordano et~al.(1998)Giordano, Laforgia, and {Pe\v
  cari\'c}}]{GLP1998}
Giordano, C., Laforgia, A., and {Pe\v cari\'c}, J. (1998).
\newblock Unified treatment of {Gautschi-Kershaw} type inequalities for the
  {Gamma} function.
\newblock \emph{J. Comput. Appl. Math.}, 99, 167--175.
\newblock \doi{10.1016/S0377-0427(98)00154-X}.

\bibitem[{Gorenflo et~al.(2020)Gorenflo, Kilbas, Mainardi, and
  Rogosin}]{GKMR2020}
Gorenflo, R., Kilbas, A.A., Mainardi, F., and Rogosin, S. (2020).
\newblock \emph{{Mittag-Leffler} Functions, Related Topics and Applications}.
\newblock Springer, Berlin, 2nd edition.
\newblock \doi{10.1007/978-3-662-61550-8}.

\bibitem[{Gorenflo et~al.(2002)Gorenflo, Loutchko, and Luchko}]{GLL2002}
Gorenflo, R., Loutchko, J., and Luchko, Y. (2002).
\newblock Computation of the {Mittag}-{Leffler} function
  {{\(E_{\alpha,\beta}(z)\)}} and its derivative.
\newblock \emph{Fract. Calc. Appl. Anal.}, 5, 491--518.

\bibitem[{Gradshteyn and Ryzhik(2007)}]{GR2007}
Gradshteyn, I.S. and Ryzhik, I.M. (2007).
\newblock \emph{Table of Integrals, Series, and Products}.
\newblock Acad. Press, Burlington, 7th edition.
\newblock \doi{10.1016/C2009-0-22516-5}.

\bibitem[{Hanneken et~al.(2013)Hanneken, Achar, and Vaught}]{HAV2013}
Hanneken, J.W., Achar, B.N.N., and Vaught, D.M. (2013).
\newblock An alpha-beta phase diagram representation of the zeros and
  properties of the {Mittag-Leffler} function.
\newblock \emph{Adv. Math. Phys.}, 421685.
\newblock \doi{10.1155/2013/421685}.

\bibitem[{McLean(2021)}]{McLean2021}
McLean, W. (2021).
\newblock Numerical evaluation of {Mittag}-{Leffler} functions.
\newblock \emph{Calcolo}, 58, 7.
\newblock \doi{10.1007/s10092-021-00398-6}.

\bibitem[{Popov(2006)}]{Popov2006}
Popov, A.Y. (2006).
\newblock On the number of real eigenvalues of a certain boundary-value problem
  for a second-order equation with fractional derivative.
\newblock \emph{Fundam. Prikl. Mat.}, 12(6), 137--155.
\newblock Russian. English translation: J. Math. Sci. (New York) 151 (2008),
  2726--2740.

\bibitem[{Popov and Sedletskii(2011)}]{PopSed}
Popov, A.Y. and Sedletskii, A.M. (2011).
\newblock Distribution of roots of {Mittag-Leffler} functions.
\newblock \emph{Sovrem. Mat. Fundam. Napravl.}, 40, 3--171.
\newblock Russian. English translation: J. Math. Sci. (New York) 190 (2013),
  209--409.

\bibitem[{{The mpmath development team}(2026)}]{mpmath}
{The mpmath development team} (2026).
\newblock \emph{{MPMATH}: a {P}ython library for arbitrary-precision
  floating-point arithmetic ({V}ersion 1.4.0)}.
\newblock \urlprefix\url{{http://mpmath.org/}}.

\end{thebibliography}

\end{document}